\documentclass[11pt]{article}
\usepackage{lmodern}
\usepackage{xurl}

\usepackage{hyperref}

\usepackage[toc,page]{appendix}
\usepackage[utf8]{inputenc}
\usepackage{amsmath, latexsym, stmaryrd, amsthm, caption, amssymb, bbm,
	,xcolor,subfig,bbm, multirow, multicol, makecell,graphics,pgfplots,bm,tabularx,a4wide,xurl,breakcites,enumitem,mathtools, comment,libertineRoman,authblk}
\PassOptionsToPackage{}{stmaryrd}
\SetSymbolFont{stmry}{bold}{U}{stmry}{m}{n}
\hypersetup{
	colorlinks=true,
	linkcolor=blue,         % Colore dei link interni
	citecolor=blue,         % Colore dei riferimenti bibliografici
	urlcolor=blue,            % Colore dei collegamenti URL
	pdfstartview=FitV
}
\numberwithin{equation}{section}
\usepackage[T1]{fontenc}
\usepackage[normalem]{ulem}

\newcommand{\di}{\mathrm d }

\newcommand{\ee}{\, \wedge \,} %AND
\newcommand{\fre}{\ar@{-}} %nei diagrammi commutativi

\newcommand{\W}{\Omega}

\newcommand{\e}{{\rm e}}

\newcommand{\N}{\mathbb{N}}
\newcommand{\R}{\mathbb{R}}

\newcommand{\E}{\mathbb{E}}
\newcommand{\Z}{\mathbb{Z}}

\newcommand{\C}{\mathbb{C}}

\renewcommand{\S}{\mathbb S}
\renewcommand{\P}{\mathbb P}

\renewcommand{\di }{\, \mathrm{d}}

\renewcommand{\e}{\mathrm e}

\DeclareMathOperator{\diag}{diag}
\DeclareMathOperator{\tr}{trace}

\def\be{\begin{eqnarray}}
	\def\ee{\end{eqnarray}}
\def\ben{\begin{eqnarray*}}
	\def\een{\end{eqnarray*}}

\usepackage[nameinlink,capitalise,noabbrev]{cleveref}
\usepackage{aliascnt}

\newtheorem{theorem}{Theorem}[section]
\crefname{theorem}{theorem}{theorems}
\Crefname{theorem}{Theorem}{Theorems}

\newaliascnt{question}{theorem}

\aliascntresetthe{question}
\crefname{question}{question}{questions}
\Crefname{question}{Question}{Questions}

\newaliascnt{lemma}{theorem}
\newtheorem{lemma}[lemma]{Lemma}
\aliascntresetthe{lemma}
\crefname{lemma}{lemma}{lemmas}
\Crefname{lemma}{Lemma}{Lemmas}

\newaliascnt{proposition}{theorem}
\newtheorem{proposition}[proposition]{Proposition}
\aliascntresetthe{proposition}
\crefname{proposition}{proposition}{propositions}
\Crefname{proposition}{Proposition}{Propositions}

\newaliascnt{corollary}{theorem}
\newtheorem{corollary}[corollary]{Corollary}
\aliascntresetthe{corollary}
\crefname{corollary}{corollary}{corollaries}
\Crefname{corollary}{Corollary}{Corollaries}

\crefname{assumption}{assumption}{assumptions}
\Crefname{assumption}{Assumption}{Assumptions}

\crefname{claim}{claim}{claims}
\Crefname{claim}{Claim}{Claims}

\theoremstyle{definition}

\newaliascnt{definition}{theorem}
\newtheorem{definition}[definition]{Definition}
\aliascntresetthe{definition}
\crefname{definition}{definition}{definitions}
\Crefname{definition}{Definition}{Definitions}

\newaliascnt{example}{theorem}

\aliascntresetthe{example}
\crefname{example}{example}{examples}
\Crefname{example}{Example}{Examples}

\newaliascnt{remark}{theorem}

\aliascntresetthe{remark}
\crefname{remark}{remark}{remarks}
\Crefname{remark}{Remark}{Remarks}

\pgfplotsset{compat=1.18}
\usepackage{subfig}

\title{Algebraic spectral representation of spherical random fields}
\author{Simmaco Di Lillo}
\affil{Department of Mathematics, University of Luxembourg, Esch-sur-Alzette, Luxembourg \newline
	{\tt{simmaco.dilillo@uni.lu}}}

\date{}                     %% if you don't need date to appear

\usepackage{titlesec}
\begin{document}
\maketitle

\begin{abstract}
Isotropic random fields on the sphere $\S^d$ can be expanded in series
of spherical harmonics with uncorrelated random coefficients, and their covariance
function is a non-negative combination of Gegenbauer polynomials. These expansions are
the basic tool for the analysis of spherical random fields, from cosmological data on
$\S^2$ to random neural networks with inputs on high-dimensional spheres. We give a
purely algebraic proof of the spectral representation of finite-variance isotropic
random fields on $\S^d$, for every $d\ge2$. The argument relies on the Peter--Weyl
theorem for $\mathrm{SO}(d+1)$, on the classification of its irreducible representations
by highest weights and on the branching rule from $\mathrm{SO}(d+1)$ to $\mathrm{SO}(d)$.
It shows that only the representations with highest weight $(\ell,0,\dots,0)$
contribute, that they are realized on harmonic polynomials of degree $\ell$, and that
the Gegenbauer polynomials arise as their unique invariants under the stabilizer of a
point. The proof requires neither mean-square continuity nor Schoenberg's theorem. This
extends to spheres of arbitrary dimension the representation-theoretic approach
developed for $\S^2$ by Marinucci and Peccati.
\end{abstract}


\section{Introduction}
This note gives a complete representation-theoretic derivation of the spectral
representation of finite-variance isotropic random fields on the sphere $\S^d$, valid for
every $d\ge2$. The abstract algebraic argument is
classical~\cite[Chapter 5]{MarinucciPeccati_libroverde}: the stochastic Peter--Weyl theorem expands
an isotropic field along the irreducible representations of the rotation group
$\mathrm{SO}(d+1)$. For $d\ge3$, however, the passage from this abstract expansion to the
concrete one in terms of spherical harmonics and Gegenbauer polynomials has not been made
explicit: which irreducible representations contribute, why all the others cancel, and
how the surviving ones are realized. We make this passage explicit using only the
classification of the irreducible representations of $\mathrm{SO}(d+1)$ by highest
weights and the branching rule from $\mathrm{SO}(d+1)$ to $\mathrm{SO}(d)$: only the
highest weights $(\ell,0,\dots,0)$ contribute, they are realized on harmonic polynomials
of degree $\ell$, and the Gegenbauer polynomials arise as their unique invariants under
the stabilizer of a point. The proof makes no use of mean-square continuity, of
Schoenberg's theorem, or of the spectral theory of the Laplace--Beltrami operator.

Isotropic random fields on the sphere, whose covariance is invariant under rotations,
model random data on spherical domains with no privileged direction, the best-known
example being the Cosmic Microwave Background radiation on
$\S^2$~\cite{MarinucciPeccati_libroverde}. Spheres of higher dimension arise in the study
of random neural networks: when the inputs are normalized to lie on $\S^d$ and the
number of neurons in the hidden layers diverges, a fully connected random neural
network converges to an isotropic Gaussian process on
$\S^d$~\cite{neal2012bayesian,Lee-et-al,g.2018gaussian,Hanin2023}, with quantitative
rates of convergence~\cite{BasteriTrevisan2024,CMSV2024,FHMNP2025}. Here $d$ is the
dimension of the data, typically large, so results valid for every $d$ are needed.

In both settings, the basic tool is the spectral representation. Let
$T=(T(x)\mid x\in\S^d)$ be an isotropic random field with finite variance. Then
\begin{equation}\label{eq:intro-spectral}
T(x)=\sum_{\ell=0}^\infty\sum_{m=1}^{n_{\ell;d}} a_{\ell m}\,Y_{\ell m}(x),
\qquad
a_{\ell m}=\int_{\S^d}T(y)\,\overline{Y_{\ell m}(y)}\,\di y,
\end{equation}
where, for every $\ell$, $(Y_{\ell m}\mid m\in[n_{\ell;d}])$ is an orthonormal basis of
spherical harmonics of degree $\ell$ (see~\Cref{sec::polynomials}). If $T$ is centered,
the coefficients are uncorrelated, with
$\E[a_{\ell m}\overline{a_{\ell'm'}}]=C_\ell\,\delta_{\ell\ell'}\delta_{mm'}$, and
the covariance of $T$ splits accordingly into frequency blocks,
\begin{equation}\label{covariance}
\E[T(x)\overline{T(y)}]=\sum_{\ell=0}^\infty C_\ell\,\frac{n_{\ell;d}}{\omega_d}\,
G_{\ell;d}(\langle x,y\rangle),\qquad x,y\in\S^d,
\end{equation}
where $G_{\ell;d}$ is the Gegenbauer polynomial of degree $\ell$
(see~\Cref{gege-invariante}), normalized by $G_{\ell;d}(1)=1$, and $\omega_d$ is the
surface area of $\S^d$. The second-order structure of $T$ is thus encoded in the
angular power spectrum $(C_\ell\mid\ell\in\N)$, the starting point of most of the
analysis of spherical isotropic fields, from regularity to
simulation~\cite{MarinucciPeccati_libroverde,LangSchwab2015}. For random neural
networks, the angular power spectrum governs the behavior of the limiting field as the
depth grows: its spectral
complexity~\cite{DMSV2025spectral}, the geometry of its excursion sets~\cite{nostro2},
the number of its critical points~\cite{DiLillo2025critical}, the large deviations of
the field centered by its spatial mean~\cite{DMP2026LDP}, and the fluctuations of
functionals of this centered field~\cite{DMM2026phase}.

There are two ways to prove~\eqref{eq:intro-spectral}. The classical one is
analytic~\cite[Section 5]{yadrenko1983spectral}: Schoenberg's theorem on continuous positive
definite functions on spheres~\cite{Schoenberg1942} first yields~\eqref{covariance},
and the $a_{\ell m}$ are then built through an isometry between the Hilbert space
spanned by $(T(x)\mid x\in\S^d)$ and $L^2(\S^d)$. Here the rotation group enters only
through its consequences on the covariance. The algebraic way starts
from the symmetry itself: isotropy is invariance under the compact group
$\mathrm{SO}(d+1)$, so one expands the field by the Peter--Weyl theorem and lets
representation theory do the rest. This viewpoint also underlies the characterization
of Gaussian fields through the independence of their Fourier
coefficients~\cite{BaldiMarinucci2007} and high-frequency limit
theorems~\cite{MarinucciPeccati2010Bernoulli}. For $d=2$, the contributing
representations are identified in~\cite{MarinucciPeccati_libroverde}: via
$\mathrm{SO}(3)\cong\mathrm{SU}(2)/\{\pm I\}$ and Euler angles $(\alpha,\beta,\gamma)$,
the matrix elements of the irreducible representations factor as
$D^\ell_{mm'}(g)=\e^{-im\alpha}\,d^\ell_{mm'}(\beta)\,\e^{-im'\gamma}$, with
$d^\ell_{mm'}$ the small Wigner matrices. This factorization reflects the fact that
$\mathrm{SO}(3)$ has rank one: for $d\ge3$ the maximal tori of $\mathrm{SO}(d+1)$ have
dimension $\lfloor(d+1)/2\rfloor\ge2$, and no analogous decomposition is available.

Our proof of~\eqref{eq:intro-spectral} and~\eqref{covariance} recovers the result
of~\cite{MarinucciPeccati_libroverde} for $d=2$. Avoiding mean-square continuity is
essential: it is known to hold automatically for measurable
isotropic fields with finite variance~\cite{mean_square}, but the proof of this fact
relies on the spectral representation obtained through the stochastic Peter--Weyl
theorem; hence it cannot be used to remove this assumption from the analytic proof
without circularity. The idea is to replace the explicit coordinates available on
$\mathrm{SO}(3)$ by the structure theory of $\mathrm{SO}(d+1)$: we lift a
square-integrable function on $\S^d$ to $\mathrm{SO}(d+1)$, expand it by the Peter--Weyl
theorem, and use the branching rule~\cite[Section 8.1]{GW2009} to discard all the
irreducible representations except those described above; the expansion then collapses
to~\eqref{eq:intro-spectral}. The extension to random fields follows from the
stochastic Peter--Weyl theorem~\cite[Theorem 5.5]{MarinucciPeccati_libroverde}, and the
orthogonality of the coefficients from Schur's lemma; see~\Cref{thm::spectral-representation}
and~\Cref{spectral-decomposition-variance}. Spherical harmonics, Gegenbauer polynomials
and the angular power spectrum thus all emerge from the symmetries of the sphere; since
only structural properties of the rotation group are used, we expect the argument to
extend to more general homogeneous spaces.

The paper is organized as follows. In \Cref{basic-results} we collect the background
on compact groups and on the representations of $\mathrm{SO}(d+1)$.
\Cref{sec::polynomials} introduces harmonic polynomials, spherical harmonics and
Gegenbauer polynomials. In \Cref{sec:representation L2} we prove the spectral
representation for deterministic functions in $L^2(\S^d)$, and in
\Cref{sec:representation L2 random} we extend it to isotropic random fields and to
their covariance functions.

\section{\texorpdfstring{Preliminaries on compact groups and on $\mathrm{SO}(d+1)$}{Preliminaries on compact groups and on SO(d+1)}}\label{basic-results}

Standard references for this material are~\cite{MR781344,MR1397028}.
Let $G$ be a compact Hausdorff topological group. We write $\int_G f(g)\,\di g$ for the
integral with respect to its Haar measure, that is, the unique translation-invariant
Radon probability measure on the Borel sets of $G$, and $L^2(G)$ for the corresponding
space of square-integrable functions $f\colon G\to\C$.

\begin{definition}\label{def::rap-gruppo}
A representation of $G$ is a pair $(\Pi,\mathfrak H)$, where $\mathfrak H$ is a
complex Hilbert space and $\Pi\colon G\to\mathrm{GL}(\mathfrak H)$ is a group
homomorphism such that the map $G\times\mathfrak H\to\mathfrak H$,
$(g,h)\mapsto\Pi(g)(h)$, is continuous. The representation is unitary if every
$\Pi(g)$ is a unitary operator, and irreducible if its only closed
$\Pi$-invariant subspaces are $\{0\}$ and $\mathfrak H$. Two representations
$(\Pi,\mathfrak H)$ and $(\Pi',\mathfrak H')$ are equivalent if there exists an
isomorphism of Hilbert spaces $\Psi\colon\mathfrak H\to\mathfrak H'$ such that
$\Psi(\Pi(g)h)=\Pi'(g)\Psi(h)$ for every $g\in G$ and $h\in\mathfrak H$.
\end{definition}

We denote by $\widehat G$ the set of equivalence classes of unitary irreducible
representations of $G$, called the dual of $G$. Every irreducible unitary
representation of $G$ is finite-dimensional~\cite[Theorem 5.2]{MR1397028}, and the
Peter--Weyl theorem reads as follows~\cite[Theorem 5.12]{MR1397028}.

\begin{theorem}[Peter--Weyl]\label{peter}
Let $\big((\Pi^i,\mathfrak H_i)\mid i\in I\big)$ contain exactly one
representative of each class in $\widehat G$, and let $(\psi^i_n\mid n\in[\dim\mathfrak H_i])$
be an orthonormal basis of $\mathfrak H_i$. Then
\[
\Big(\sqrt{\dim\mathfrak H_i}\,\langle\Pi^i(\cdot)\psi^i_n,\psi^i_m\rangle_{\mathfrak H_i}
\;\Big|\; i\in I,\ n,m\in[\dim\mathfrak H_i]\Big)
\]
is an orthonormal basis of $L^2(G)$.
\end{theorem}

The Peter--Weyl theorem also has a stochastic counterpart~\cite[Theorem 5.5]{MarinucciPeccati_libroverde}. A random field on $G$ is a
jointly measurable map $T\colon\W\times G\to\C$ defined on a probability space
$(\W,\mathcal F,\P)$; it is square-integrable if $\E\int_G|T(g)|^2\,\di g<\infty$, and
$2$-weakly isotropic if $\E|T(g)|^2<\infty$ and
$\E[T(hg)\overline{T(hg')}]=\E[T(g)\overline{T(g')}]$ for all $h,g,g'\in G$. For such a
field and $[\Pi]\in\widehat G$, let $T^\Pi(\omega,\cdot)$ denote the orthogonal projection
of $T(\omega,\cdot)$ onto the span of the matrix coefficients of $\Pi$ in $L^2(G)$. 

\begin{theorem}[Stochastic Peter--Weyl]\label{stoch-peter}
Let $T$ be a square-integrable $2$-weakly isotropic random field on $G$. Then
$$T=\sum_{[\Pi]\in\widehat G}T^\Pi\,$$
 where, for every enumeration of $\widehat G$, the
series converges both in $L^2(\W\times G,\P\otimes\di g)$ and in $L^2(\P)$ for every fixed
$g\in G$.
\end{theorem}

We shall also use Schur's lemma; see~\cite[Theorem 2.29]{MarinucciPeccati_libroverde}.

\begin{lemma}[Schur]\label{schur2}
Let $(\Pi,\mathfrak H)$ and $(\Pi',\mathfrak H')$ be irreducible representations of $G$,
and let $f\colon\mathfrak H\to\mathfrak H'$ be a linear map such that
$f\circ\Pi(g)=\Pi'(g)\circ f$ for every $g\in G$.
\begin{itemize}
   \item If $\Pi$ and $\Pi'$ are not equivalent, then $f=0$.
   \item If $\Pi$ and $\Pi'$ are equivalent, then $f$ is a scalar multiple of an
isomorphism $\Psi$ as in~\Cref{def::rap-gruppo}; in particular, if
$(\Pi',\mathfrak H')=(\Pi,\mathfrak H)$, then $f$ is a scalar multiple of the identity.
\end{itemize}
\end{lemma}

The irreducible representations of $\mathrm{SO}(d+1)$ are classified by their
highest weights; we briefly recall how, referring to~\cite[Chapter 12]{MR3331229}
for details. Let $r=\lfloor (d+1)/2\rfloor$ and let
$\mathbb T\subseteq\mathrm{SO}(d+1)$ be the maximal torus of block-diagonal rotations
$t_\theta=\diag(R_{\theta_1},\dots,R_{\theta_r})$ if $d+1=2r$, and
$t_\theta=\diag(R_{\theta_1},\dots,R_{\theta_r},1)$ if $d+1=2r+1$, where
$\theta\in\R^r$ and $R_{\theta_j}$ is the rotation by the angle $\theta_j$ in $\R^2$. If
$(\Pi,\mathfrak H)$ is an irreducible unitary representation of $\mathrm{SO}(d+1)$, the
commuting unitary operators $\Pi(t_\theta)$ split $\mathfrak H$ into
joint eigenspaces, on each of which $\Pi(t_\theta)$ acts as multiplication by
$\e^{i(\lambda_1\theta_1+\dots+\lambda_r\theta_r)}$ for some
$\lambda=(\lambda_1,\dots,\lambda_r)\in\Z^r$; we call $\lambda$ a weight of $\Pi$. The
largest weight of $\Pi$ in the lexicographic order is called its highest weight. By the
theorem of the highest weight, two irreducible representations are equivalent if and
only if they have the same highest weight, and the possible highest weights are the
following~\cite[Propositions 3.1.19--3.1.20 and Theorems 3.2.5 and 5.5.21]{GW2009}.

\begin{corollary}\label{bijection2r}
Set
\begin{equation*}
\begin{aligned}
\mathcal{L}_{2r}   &= \{ (\lambda_1,\dots,\lambda_r)\in\Z^r
   \mid \lambda_1\ge\lambda_2\ge\dotsb\ge\lambda_{r-1}\ge|\lambda_r|\},
   & r &\ge 1,\\
\mathcal{L}_{2r+1} &= \{ (\lambda_1,\dots,\lambda_r)\in\Z^r
   \mid \lambda_1\ge\lambda_2\ge\dotsb\ge\lambda_{r-1}\ge\lambda_r\ge 0\},
   & r &\ge 1,
\end{aligned}
\end{equation*}
where for $r=1$ the chain of inequalities is empty, so that $\mathcal L_2=\Z$ and
$\mathcal L_3=\N$. For every $d\ge1$, the highest weight gives a one-to-one
correspondence between $\widehat{\mathrm{SO}(d+1)}$ and $\mathcal L_{d+1}$.
\end{corollary}

Finally, we recall the branching rule from $\mathrm{SO}(d+1)$ to $\mathrm{SO}(d)$, as
stated in~\cite[Theorems 8.1.3--8.1.4]{GW2009}.

\begin{lemma}[Branching]\label{branching-2r}
Let $d\ge2$, $r=\lfloor (d+1)/2\rfloor$, and let $\mathcal L_{d+1}$, $\mathcal L_d$ be
the sets defined in~\Cref{bijection2r}. Let $\lambda\in\mathcal L_{d+1}$, and let
$(\Pi^\lambda,\mathfrak H^\lambda)$ be the irreducible unitary representation of
$\mathrm{SO}(d+1)$ with highest weight $\lambda$. If
$K=\{g\in\mathrm{SO}(d+1)\mid ge_1=e_1\}\cong\mathrm{SO}(d)$, then
\[
\mathfrak H^\lambda=\bigoplus_{\mu\in\mathcal U_\lambda}\mathfrak H^\lambda_\mu,
\]
where each $(\Pi^\lambda|_{\mathfrak H^\lambda_\mu},\mathfrak H^\lambda_\mu)$ is an
irreducible representation of $K$ with highest weight $\mu\in\mathcal L_d$, and
$\mathcal U_\lambda$ consists of those $\mu\in\mathcal L_d$ satisfying
\[
\lambda_1\ge\mu_1\ge\lambda_2\ge\mu_2\ge\cdots\ge\lambda_{r-1}\ge\mu_{r-1}, \qquad \begin{cases}
\mu_{r-1}\ge|\lambda_r| & \text{if $d$ is odd,}\\[2pt]
\mu_{r-1}\ge\lambda_r\ge|\mu_r| & \text{if $d$ is even.}
\end{cases}
\]
\end{lemma}

\section{Harmonic polynomials and spherical harmonics}\label{sec::polynomials}

To apply the Peter--Weyl theorem to $\mathrm{SO}(d+1)$, one would in principle need an
explicit realization of every irreducible unitary representation of $\mathrm{SO}(d+1)$.
As we shall see in~\Cref{sec:representation L2}, however, only the representations whose
highest weight corresponds to $(\ell,0,\dots,0)$, $\ell\in\N$, contribute to the
expansion of functions on $\S^d$. In this section we realize these representations on
spaces of harmonic polynomials, and we introduce spherical harmonics and Gegenbauer
polynomials.

\smallskip 
For $\ell\in\N$, let $\mathbb Y_\ell^d$ be the space of harmonic
homogeneous polynomials of degree $\ell$ in $d+1$ variables with complex coefficients,
i.e.\ homogeneous polynomials $p$ of degree $\ell$ such that $\Delta_{\R^{d+1}}p=0$, where
$\Delta_{\R^{d+1}}=\sum_{i=1}^{d+1}\partial_{x_i}^2$. It is well known that
\begin{equation}\label{nelld}
\dim\mathbb Y_\ell^d=n_{\ell;d}=\frac{2\ell+d-1}{\ell}\binom{\ell+d-2}{\ell-1}
\end{equation}
for $\ell\ge1$, while $n_{0;d}=1$. We endow $\mathbb Y_\ell^d$ with the
Bombieri inner product: for $p(x)=\sum_{|\alpha|=\ell}p_\alpha x^\alpha$ and
$q(x)=\sum_{|\alpha|=\ell}q_\alpha x^\alpha$,
\[\langle p,q\rangle_{\mathbb Y_\ell^d}:=\sum_{|\alpha|=\ell}\frac{\alpha!}{\ell!}\,
p_\alpha\overline{q_\alpha}\,,\]
where $\alpha!=\alpha_1!\dotsb\alpha_{d+1}!$. This inner product admits the integral
representation~\cite[Theorem 1.1.8]{MR3060033}
\begin{equation}\label{inva-bombieri}
\langle p,q\rangle_{\mathbb Y_\ell^d}=\frac{2^\ell}{\ell!\,\omega_d}
\left(\frac{d+1}2\right)_\ell\int_{\S^d}p(x)\overline{q(x)}\,\di x\,,
\end{equation}
where $\omega_d$ is the surface area of $\S^d$ and $(a)_\ell$ denotes the Pochhammer symbol.

The space $\mathbb Y_\ell^d$ and the Bombieri inner product are natural choices, since
both are invariant under the action of $\mathrm{SO}(d+1)$ by rotations. For the inner
product, this follows from~\eqref{inva-bombieri} and the rotation invariance of the
Lebesgue measure. For the space, let $A\in\mathrm{SO}(d+1)$ and $p\in\mathbb Y_\ell^d$. The polynomial
$q:=p\circ A^\top$ is homogeneous of degree $\ell$ and, denoting by $D^2$ the Hessian
matrix, $D^2q(x)=A\,D^2p(A^\top x)\,A^{-1}$, since $A^\top=A^{-1}$. As the trace is
invariant under conjugation,
\[
\Delta q(x)=\tr\!\bigl(D^2q(x)\bigr)=\tr\!\bigl(D^2p(A^\top x)\bigr)=(\Delta p)(A^\top x)=0.
\]
Hence $\mathrm{SO}(d+1)$ acts on $\mathbb Y_\ell^d$, and this action is unitary
by~\eqref{inva-bombieri}. The following classical fact identifies the resulting
representation; see~\cite[Theorem 5.6.11 and its proof]{GW2009}, where the highest
weight is $\ell\varepsilon_1$, and~\cite{MR3060033}.

\begin{lemma}\label{lemm-esplicita}
The map
\[\Pi\colon\mathrm{SO}(d+1)\to\mathrm{GL}(\mathbb Y_\ell^d),\qquad \Pi(A)p=p\circ A^{-1},\]
is an irreducible unitary representation of $\mathrm{SO}(d+1)$, whose equivalence class
corresponds, via the bijection of~\Cref{bijection2r}, to $(\ell,0,\dots,0)$.
\end{lemma}

\Cref{lemm-esplicita} realizes the relevant representations on spaces of polynomials
on $\R^{d+1}$, whereas the spectral representation concerns functions on $\S^d$. We pass
from one to the other by restriction. Since every $p\in\mathbb Y_\ell^d$ satisfies
$p(x)=\|x\|^\ell\,p(x/\|x\|)$, it is determined by its restriction to $\S^d$, so that the
restriction map is a bijection from $\mathbb Y_\ell^d$ onto its image. We therefore
identify each $p\in\mathbb Y_\ell^d$ with its restriction to $\S^d$, and we call each
such restriction a spherical harmonic of degree $\ell$. By~\eqref{inva-bombieri}, this
bijection is, up to a constant factor, an isometry from $\mathbb Y_\ell^d$ with the
Bombieri inner product into $L^2(\S^d)$; in particular,
$(\Pi,\mathbb Y_\ell^d)$ can equivalently be seen as acting on spherical harmonics with
the $L^2(\S^d)$ structure. From now on, $(Y_{\ell m}\mid m\in[n_{\ell;d}])$ denotes a
basis of spherical harmonics of degree $\ell$ which is orthonormal in $L^2(\S^d)$.

Since $\mathrm{SO}(d+1)$ acts transitively on $\S^d$, every point of $\S^d$ is of the
form $ge_1$, and $g$ is determined up to right multiplication by the stabilizer of $e_1$.
Accordingly, in the proof of~\Cref{l2-dec} a function $f$ on $\S^d$ is lifted to the
function $g\mapsto f(ge_1)$ on $\mathrm{SO}(d+1)$, which is invariant under this
stabilizer. For this reason, the harmonic polynomials invariant under the stabilizer of
$e_1$ play a central role. We say that $p\in\C[x_1,\dots,x_{d+1}]$ is
invariant under
$K\subseteq\mathrm{SO}(d+1)$ if
\begin{equation}\label{invariance}
p(Ax)=p(x),\qquad A\in K,\quad x\in\R^{d+1}.
\end{equation}
The next lemma identifies these polynomials, and at the same time defines the
Gegenbauer polynomials through the addition formula; it is the key ingredient in the
proof of~\Cref{l2-dec}. The lemma is classical; see
e.g.~\cite[Chapter 2]{Atkinson}. We include a short proof, adapted to our notation, for
the reader's convenience.

\begin{lemma}\label{gege-invariante}
Let $d\ge2$ and fix a basis $(Y_{\ell m}\mid m\in[n_{\ell;d}])$ of the spherical
harmonics of degree $\ell$ which is orthonormal in $L^2(\S^d)$. Then there exists a
polynomial $G_{\ell;d}$ such that
\begin{equation}\label{additional}
G_{\ell;d}(\langle x,y\rangle)=\frac{\omega_d}{n_{\ell;d}}\sum_{m=1}^{n_{\ell;d}}
Y_{\ell m}(x)\overline{Y_{\ell m}(y)}\,,\qquad x,y\in\S^d.
\end{equation}
Moreover, if $K=\{A\in\mathrm{SO}(d+1)\mid Ae_1=e_1\}$ is the stabilizer of $e_1$ in
$\mathrm{SO}(d+1)$, the elements of $\mathbb Y_\ell^d$ that are invariant under $K$ are
exactly the multiples of $G_{\ell;d}(\langle\,\cdot\,,e_1\rangle)$.
\end{lemma}

\begin{proof}
\textbf{Step 1: invariant polynomials.} Let $p\in\mathbb Y_\ell^d$
satisfy~\eqref{invariance} and write $x=(x_1,x')$ with $x'\in\R^d$. Since $d\ge2$, for
every $x'\in\R^d$ there exist $A,B\in\mathrm{SO}(d)$ such that $Ax'=\|x'\|e_1$ and
$Bx'=-\|x'\|e_1$; note that $\mathrm{diag}(1,A),\mathrm{diag}(1,B)\in K$. By the
invariance of $p$ under $\mathrm{diag}(1,A)$ and by homogeneity,
$p(x)=p(x_1,\|x'\|e_1)=\sum_{j=0}^{\ell}c_j\,x_1^{\ell-j}\|x'\|^j$ for some
$c_j\in\C$. The invariance under $\mathrm{diag}(1,B)$ gives
$p(x_1,\|x'\|e_1)=p(x_1,-\|x'\|e_1)$, so that $c_j=0$ for every odd $j$. Hence
\begin{equation}\label{gege-form}
p(x)=\sum_{k=0}^{\lfloor\ell/2\rfloor}c_{2k}\,x_1^{\ell-2k}\,\|x'\|^{2k}.
\end{equation}
Since
\begin{gather*}
\frac{\partial^2}{\partial x_1^2}\big(x_1^{\ell-2k}\|x'\|^{2k}\big)
=(\ell-2k)(\ell-2k-1)\,x_1^{\ell-2k-2}\|x'\|^{2k},\\
\Delta_{\R^d}\|x'\|^{2k}=2k(2k+d-2)\,\|x'\|^{2k-2},
\end{gather*}
the coefficient of $x_1^{\ell-2k-2}\|x'\|^{2k}$ in $\Delta_{\R^{d+1}}p$ equals
$(\ell-2k)(\ell-2k-1)\,c_{2k}+2(k+1)(2k+d)\,c_{2k+2}$. Hence the harmonicity condition
$\Delta_{\R^{d+1}}p=0$ is equivalent to the following recursion for the coefficients:
\begin{equation}\label{gege-rec}
c_{2k+2}=-\frac{(\ell-2k)(\ell-2k-1)}{2(k+1)(2k+d)}\,c_{2k},\qquad k\ge0\,.
\end{equation}
In summary, every $p\in\mathbb Y_\ell^d$ satisfying~\eqref{invariance} is uniquely
determined by $c_0$. In particular, if $g$ is the polynomial associated with $c_0=1$,
then $p$ is a scalar multiple of $g(\langle\,\cdot\,,e_1\rangle)$.

\smallskip \noindent
\textbf{Step 2: addition formula.} Set
$\mathbf Y_\ell(x):=(Y_{\ell 1}(x),\dots,Y_{\ell n_{\ell;d}}(x))\in\C^{n_{\ell;d}}$, so that
\[
F(x,y):=\sum_{m=1}^{n_{\ell;d}}Y_{\ell m}(x)\overline{Y_{\ell m}(y)}
=\langle\mathbf Y_\ell(x),\mathbf Y_\ell(y)\rangle_{\C^{n_{\ell;d}}}.
\]
For $A\in\mathrm{SO}(d+1)$, the functions $Y_{\ell m}\circ A$ form another orthonormal
basis of the spherical harmonics of degree $\ell$, by~\Cref{lemm-esplicita} and the rotation
invariance of the Lebesgue measure. Hence there exists a unitary matrix $U$ such that
$\mathbf Y_\ell(x)=U\,\mathbf Y_\ell(Ax)$ for every $x\in\S^d$ (the change of basis between two
orthonormal bases is unitary), and therefore $\langle\mathbf Y_\ell(x),\mathbf Y_\ell(y)\rangle_{\C^{n_{\ell;d}}}=\langle\mathbf Y_\ell(Ax),\mathbf Y_\ell(Ay)\rangle_{\C^{n_{\ell;d}}}$. Since $\mathrm{SO}(d+1)$ acts transitively on the pairs $(x,y)$ with a given inner product, $F(x,y)$ depends only on $\langle x,y\rangle$. 
Moreover, $x\mapsto F(x,e_1)$ is a spherical harmonic of degree $\ell$, being a linear
combination of spherical harmonics, and it is invariant under $K$; hence Step~1 yields
$F(x,e_1)=\lambda\,g(\langle x,e_1\rangle)$ for some $\lambda\in\C$. Finally,
\[F(e_1,e_1)=F(x,x)=\sum_{m=1}^{n_{\ell;d}}Y_{\ell m}(x)\overline{Y_{\ell m}(x)}\,,\]
and integrating over $\S^d$ and using the orthonormality of the spherical harmonics, we
obtain $F(e_1,e_1)=\frac{n_{\ell;d}}{\omega_d}$. The claim follows since $g(1) = c_0 = 1$.
\end{proof}

Since $\langle x,y\rangle$ takes every value in $[-1,1]$, $G_{\ell;d}$ is uniquely
determined by~\eqref{additional}. It is the classical Gegenbauer polynomial of
degree $\ell$, i.e.\ the orthogonal polynomial of degree $\ell$ on $[-1,1]$ with respect to
the weight $(1-u^2)^{d/2-1}$~\cite{Szego}, normalized so that $G_{\ell;d}(1)=1$,
and~\eqref{additional} is the classical addition formula.

\section{\texorpdfstring{Spectral representation in $L^2(\S^d)$}{Spectral representation in L2(Sd)}}\label{sec:representation L2}

In this section we prove the spectral representation of a deterministic function
$f\in L^2(\S^d)$ (\Cref{l2-dec}). We lift $f$ to a function on $\mathrm{SO}(d+1)$ and
expand it by the Peter--Weyl theorem, as a sum over $\lambda\in\mathcal L_{d+1}$ of
double sums of matrix coefficients of the representation with highest weight $\lambda$.
The proof then consists of three steps:
\begin{enumerate}
\item only the representations with highest weight $(\ell,0,\dots,0)$ contribute;
\item for each $\ell$, only one column of matrix coefficients survives;
\item each surviving term is a combination of spherical harmonics of degree $\ell$.
\end{enumerate}
By~\Cref{lemm-esplicita}, the representations in the first step are realized on the
spaces $\mathbb Y_\ell^d$, which makes the second and third steps explicit.

\begin{proposition}\label{l2-dec}
Let $d\ge2$, let $f\in L^2(\S^d)$ and, for every $\ell$, let
$(Y_{\ell m}\mid m\in[n_{\ell;d}])$ be an orthonormal basis (with respect to the
Lebesgue measure on $\S^d$) of spherical harmonics of degree $\ell$. Then
\[f(y)=\sum_{\ell=0}^\infty\sum_{m=1}^{n_{\ell;d}}a_{\ell m}Y_{\ell m}(y)\,,\qquad
a_{\ell m}=\langle f,Y_{\ell m}\rangle_{L^2(\S^d)},\]
where the series converges in $L^2(\S^d)$. In particular,
$(Y_{\ell m}\mid\ell\in\N,\ m\in[n_{\ell;d}])$ is an orthonormal basis of $L^2(\S^d)$.
\end{proposition}

\begin{proof}
Since the proof is the same in the even and in the odd case, we give it only for
$d+1=2r$. Let
\[f_{\mathrm{SO}(d+1)}\colon\mathrm{SO}(d+1)\to\C,\qquad g\mapsto f(ge_1)\,.\]
We note that $f_{\mathrm{SO}(d+1)}\in L^2(\mathrm{SO}(d+1))$. Indeed,
\begin{align}
  \label{argo-int-finito}
\int_{\mathrm{SO}(d+1)}\bigl|f_{\mathrm{SO}(d+1)}(g)\bigr|^2\,\di g
=\int_{\mathrm{SO}(d+1)}|f(ge_1)|^2\,\di g
=\omega_d^{-1}\int_{\S^d}|f(x)|^2\,\di x<\infty,
\end{align}
where the second equality holds because the pushforward of the Haar measure on
$\mathrm{SO}(d+1)$ under $g\mapsto ge_1$ is the unique rotation-invariant probability
measure on $\S^d$, namely $\omega_d^{-1}\di x$.

We can therefore apply the Peter--Weyl theorem. For $\lambda\in\mathcal L_{d+1}$, let
$(\Pi^\lambda,\mathfrak H^\lambda)$ be the irreducible unitary representation of
$\mathrm{SO}(d+1)$ with highest weight $\lambda$, set
$d^\lambda:=\dim\mathfrak H^\lambda$, and let $(\psi_j^\lambda\mid j\in[d^\lambda])$ be
an orthonormal basis of $\mathfrak H^\lambda$. By~\Cref{peter} and~\Cref{bijection2r},
\begin{equation}\label{PW-expansion}
f_{\mathrm{SO}(d+1)}(g)
=\sum_{\lambda\in\mathcal L_{d+1}}d^\lambda
  \sum_{i,j=1}^{d^\lambda}b_{ij}^\lambda\,
  \langle\Pi^\lambda(g)\psi_i^\lambda,\psi_j^\lambda\rangle_{\mathfrak H^\lambda},
\end{equation}
where
\begin{equation*}\label{PW-coefficients}
b_{ij}^\lambda
=\int_{\mathrm{SO}(d+1)}f_{\mathrm{SO}(d+1)}(g)\,
  \overline{\langle\Pi^\lambda(g)\psi_i^\lambda,\psi_j^\lambda
  \rangle_{\mathfrak H^\lambda}}\,\di g\,.
\end{equation*}

\smallskip\noindent
\textbf{An alternative expression for $\boldsymbol{b_{ij}^\lambda}$.} By the invariance
of the Haar measure, for any $k\in\mathrm{SO}(d+1)$ such that $ke_1=e_1$ we have
\begin{equation}\label{pluggin}
\begin{aligned}
b_{ij}^\lambda&=\int_{\mathrm{SO}(d+1)}f(gke_1)\,
\overline{\langle\Pi^\lambda(gk)\psi_i^\lambda,\psi_j^\lambda\rangle_{\mathfrak H^\lambda}}
\,\di g\\
&=\int_{\mathrm{SO}(d+1)}f(ge_1)\,
\overline{\langle\Pi^\lambda(gk)\psi_i^\lambda,\psi_j^\lambda\rangle_{\mathfrak H^\lambda}}
\,\di g\,.
\end{aligned}
\end{equation}
Since $(\psi_i^\lambda\mid i\in[d^\lambda])$ is an orthonormal basis,
\[\Pi^\lambda(k)\psi_i^\lambda=\sum_{s=1}^{d^\lambda}
\langle\Pi^\lambda(k)\psi_i^\lambda,\psi_s^\lambda\rangle_{\mathfrak H^\lambda}\,
\psi_s^\lambda\,,\]
and plugging this identity into~\eqref{pluggin} we obtain
\[b_{ij}^\lambda=\int_{\mathrm{SO}(d+1)}f(ge_1)\sum_{s=1}^{d^\lambda}
\overline{\langle\Pi^\lambda(k)\psi_i^\lambda,\psi_s^\lambda\rangle_{\mathfrak H^\lambda}
\langle\Pi^\lambda(g)\psi_s^\lambda,\psi_j^\lambda\rangle_{\mathfrak H^\lambda}}\,\di g\,.\]
Integrating over $K$, whose Haar measure is a probability measure, we get
\begin{equation}\label{bij}
b_{ij}^\lambda=\sum_{s=1}^{d^\lambda}A_{s;i}^\lambda\,b_{sj}^\lambda,\qquad
A_{s;i}^\lambda=\int_K\overline{\langle\Pi^\lambda(k)\psi_i^\lambda,\psi_s^\lambda
\rangle_{\mathfrak H^\lambda}}\,\di k\,.
\end{equation}

\smallskip\noindent
\textbf{$\boldsymbol{b_{ij}^\lambda=0}$ for $\boldsymbol{\lambda\neq(\ell,0,\dotsc,0)}$.}
Let $\lambda=(\lambda_1,\dots,\lambda_r)$. By~\Cref{branching-2r}, every
$\psi_i^\lambda$ can be decomposed as
\[\psi_i^\lambda=\sum_{\mu\in\mathcal U_\lambda}a_{i;\mu}\,\psi_{i;\mu}^\lambda,\]
where $\psi_{i;\mu}^\lambda\in\mathfrak H^\lambda_\mu$ are unit vectors and
$a_{i;\mu}\in\C$. Recalling the definition of $A_{s;i}^\lambda$ in~\eqref{bij}, we obtain
\begin{align*}
A_{s;i}^\lambda=&
\sum_{\substack{\mu,\nu\in\mathcal U_\lambda\\ \mu\neq\nu}}\overline{a_{i;\mu}}\,a_{s;\nu}
\int_K\overline{\langle\Pi^\lambda(k)\psi_{i;\mu}^\lambda,\psi_{s;\nu}^\lambda
\rangle_{\mathfrak H^\lambda}}\,\di k+\sum_{\mu\in\mathcal U_\lambda}\overline{a_{i;\mu}}\,a_{s;\mu}
\int_K\overline{\langle\Pi^\lambda(k)\psi_{i;\mu}^\lambda,\psi_{s;\mu}^\lambda
\rangle_{\mathfrak H^\lambda}}\,\di k\\
=&\sum_{\mu\in\mathcal U_\lambda}\overline{a_{i;\mu}}\,a_{s;\mu}
\int_K\overline{\langle\Pi^\lambda(k)\psi_{i;\mu}^\lambda,\psi_{s;\mu}^\lambda
\rangle_{\mathfrak H^\lambda}}\,\di k\,,
\end{align*}
where the first sum vanishes because, for $\mu\neq\nu$, the subspace
$\mathfrak H^\lambda_\mu$ is $K$-invariant, so that
$\Pi^\lambda(k)\psi_{i;\mu}^\lambda\in\mathfrak H^\lambda_\mu$, and
$\mathfrak H^\lambda_\mu\perp\mathfrak H^\lambda_\nu$.

Let $(\Sigma,\C)$ be the trivial representation of $K$, i.e.\ $\Sigma(k)z=z$. By the
branching rule, $(\Sigma,\C)$ and
$(\Pi^\lambda|_{\mathfrak H^\lambda_\mu},\mathfrak H^\lambda_\mu)$ are not
equivalent\footnote{The highest weight of $(\Sigma,\C)$ is $0$, whereas
$0\notin\mathcal U_\lambda$, because $\lambda_q\neq0$ for some $q\ge2$ by assumption on
$\lambda$.}; hence the Peter--Weyl theorem (\Cref{peter}) applied to the compact group $K$
gives
\[
\int_K\overline{\langle\Pi^\lambda(k)\psi_{i;\mu}^\lambda,
\psi_{s;\mu}^\lambda\rangle_{\mathfrak H^\lambda}}\,
\langle\Sigma(k)z_0,z_0\rangle_\C\,\di k=0,
\qquad z_0\in\C,\ |z_0|=1.
\]
Since $\langle\Sigma(k)z_0,z_0\rangle_\C=|z_0|^2=1$, we conclude that
\[
\int_K\overline{\langle\Pi^\lambda(k)\psi_{i;\mu}^\lambda,
\psi_{s;\mu}^\lambda\rangle_{\mathfrak H^\lambda}}\,\di k=0\,.
\]

\smallskip\noindent
\textbf{The case $\boldsymbol{\lambda=(\ell,0,\dotsc,0)}$, $\boldsymbol{\ell\in\N}$.} By~\Cref{lemm-esplicita}, we identify
$(\Pi^\ell,\mathfrak H^\ell)$ with $(\Pi,\mathbb Y_\ell^d)$ and we choose the orthonormal
basis $(\psi_j\mid j\in[n_{\ell;d}])$ of $\mathbb Y_\ell^d$ in such a way that, on
$\S^d$, $\psi_1=c_1\,G_{\ell;d}(\langle\cdot,e_1\rangle)$, where $c_1>0$ is a normalizing
constant. Let
\[w:=\sum_{s=1}^{n_{\ell;d}}\Big(\int_K\langle\Pi(k)\psi_i,\psi_s\rangle\,\di k\Big)\psi_s\,.\]
Assume for the moment that $w$ is invariant under the action of $K$. Then, by
\Cref{gege-invariante}, $w$ is proportional to $\psi_1$ and, since
$(\psi_s\mid s\in[n_{\ell;d}])$ is a basis,
\[\int_K\langle\Pi(k)\psi_i,\psi_s\rangle\,\di k=0,\qquad s\neq1\,.\]
Recalling~\eqref{bij}, we obtain
\[b_{ij}=\Big(\int_K\overline{\langle\Pi(k)\psi_i,\psi_1\rangle}\,\di k\Big)b_{1j}\,.\]
Using again~\Cref{gege-invariante}, we have $\Pi(k)\psi_1=\psi_1$, and hence
\[\langle\Pi(k)\psi_i,\psi_1\rangle=\langle\Pi(k)\psi_i,\Pi(k)\psi_1\rangle
=\langle\psi_i,\psi_1\rangle=\delta_{i,1}\,,\]
by the unitarity of $\Pi$ and the orthonormality of the basis. Thus $b_{ij}=0$ if
$i\neq1$.

We now prove that $w$ is invariant. For any $k_0\in K$, the left-invariance of the Haar
measure yields
\begin{equation}\label{bbbbb000}
\begin{aligned}
w&=\sum_{s=1}^{n_{\ell;d}}\Big(\int_K\langle\Pi(k_0k)\psi_i,\psi_s\rangle\,\di k\Big)\psi_s\\
&=\sum_{u=1}^{n_{\ell;d}}\Big(\int_K\langle\Pi(k)\psi_i,\psi_u\rangle\,\di k\Big)
\sum_{s=1}^{n_{\ell;d}}\langle\Pi(k_0)\psi_u,\psi_s\rangle\,\psi_s\\
&=\sum_{u=1}^{n_{\ell;d}}\Big(\int_K\langle\Pi(k)\psi_i,\psi_u\rangle\,\di k\Big)
\Pi(k_0)\psi_u=\Pi(k_0)w\,,
\end{aligned}
\end{equation}
where in the second equality we used that, for every $v\in\mathbb Y_\ell^d$,
\begin{align*}
\Pi(k_0k)v=\Pi(k_0)\Big(\sum_{s=1}^{n_{\ell;d}}\langle\Pi(k)v,\psi_s\rangle\psi_s\Big)
=\sum_{s=1}^{n_{\ell;d}}\langle\Pi(k)v,\psi_s\rangle\,\Pi(k_0)\psi_s\,,
\end{align*}
while the third equality follows from the orthonormality of
$(\psi_s\mid s\in[n_{\ell;d}])$.

\smallskip\noindent
\textbf{Conclusion.} The previous steps and~\eqref{PW-expansion} yield, in
$L^2(\mathrm{SO}(d+1))$,
\begin{equation}\label{PW-reduced}
f_{\mathrm{SO}(d+1)}(g)=\sum_{\ell=0}^\infty n_{\ell;d}\sum_{j=1}^{n_{\ell;d}}b_{1j}^\ell\,
\langle\Pi^\ell(g)\psi_1^\ell,\psi_j^\ell\rangle_{\mathbb Y_\ell^d}\,,
\end{equation}
where we identify $\ell$ with $(\ell,0,\dots,0)$. Set
$S_\ell:=\frac{2^\ell}{\ell!\,\omega_d}\big(\frac{d+1}{2}\big)_\ell$, the constant
in~\eqref{inva-bombieri}. Since $\Pi^\ell(g)\psi_1^\ell=\psi_1^\ell\circ g^{-1}$ and
$\psi_1^\ell=c_1\,G_{\ell;d}(\langle\cdot,e_1\rangle)$ on $\S^d$,~\eqref{inva-bombieri}
gives
\[
\langle\Pi^\ell(g)\psi_1^\ell,\psi_j^\ell\rangle_{\mathbb Y_\ell^d}
=S_\ell\,c_1\int_{\S^d}G_{\ell;d}(\langle g^{-1}x,e_1\rangle)\,\overline{\psi_j^\ell(x)}\,\di x
=S_\ell\,c_1\int_{\S^d}G_{\ell;d}(\langle x,ge_1\rangle)\,\overline{\psi_j^\ell(x)}\,\di x .
\]
By~\eqref{inva-bombieri}, $(\sqrt{S_\ell}\,\psi_s^\ell\mid s\in[n_{\ell;d}])$ is an
orthonormal basis of $\mathbb Y_\ell^d$ in $L^2(\S^d)$, so that the addition
formula~\eqref{additional} gives
\[
\int_{\S^d}G_{\ell;d}(\langle x,y\rangle)\,\overline{\psi_j^\ell(x)}\,\di x
=\frac{\omega_d}{n_{\ell;d}}\sum_{s=1}^{n_{\ell;d}}\overline{\psi_s^\ell(y)}\,
S_\ell\int_{\S^d}\psi_s^\ell(x)\,\overline{\psi_j^\ell(x)}\,\di x
=\frac{\omega_d}{n_{\ell;d}}\,\overline{\psi_j^\ell(y)} .
\]
Hence the $\ell$-th term of~\eqref{PW-reduced} equals $F_\ell(ge_1)$, where
$F_\ell:=\omega_d\,S_\ell\,c_1\sum_{j}b_{1j}^\ell\,\overline{\psi_j^\ell}$. Since the
Laplacian has real coefficients, $\overline{\psi_j^\ell}\in\mathbb Y_\ell^d$, so that
$F_\ell$ is a spherical harmonic of degree $\ell$. As $\varphi\mapsto\varphi(\,\cdot\,e_1)$
is, up to the factor $\omega_d^{-1/2}$, an isometry from $L^2(\S^d)$ into
$L^2(\mathrm{SO}(d+1))$,~\eqref{PW-reduced} gives $f=\sum_\ell F_\ell$ in $L^2(\S^d)$.
Finally, spherical harmonics of different degrees are orthogonal in
$L^2(\S^d)$~\cite{Atkinson}; hence $F_\ell$ is the orthogonal projection of $f$ onto the
spherical harmonics of degree $\ell$, that is,
$F_\ell=\sum_m a_{\ell m}Y_{\ell m}$ with $a_{\ell m}=\langle f,Y_{\ell m}\rangle_{L^2(\S^d)}$,
which concludes the proof.
\end{proof}

\section{Isotropic random fields}\label{sec:representation L2 random}

As in~\Cref{basic-results}, a random field on $\S^d$ is a jointly measurable map
$T\colon\W\times\S^d\to\C$, and we write $T=(T(x)\mid x\in\S^d)$. The notion of
$2$-weak isotropy introduced there for fields on a group has a natural analogue on
$\S^d$, where $\mathrm{SO}(d+1)$ acts by rotations.

\begin{definition}\label{iso-campi}
A random field $T$ on $\S^d$ is called ($2$-weakly) isotropic if $\E|T(x)|^2<\infty$ for every
$x\in\S^d$ and
\[
\E\big[T(hx)\,\overline{T(hy)}\big]=\E\big[T(x)\,\overline{T(y)}\big],
\qquad x,y\in\S^d,\quad h\in\mathrm{SO}(d+1).
\]
\end{definition}

Thus $T$ is ($2$-weakly) isotropic if and only if its lift $g\mapsto T(ge_1)$ is a $2$-weakly isotropic
field on $\mathrm{SO}(d+1)$.  Note also that, by
transitivity, $\E|T(x)|^2=\E|T(e_1)|^2$ for every $x\in\S^d$, and hence, by the
Cauchy--Schwarz inequality,
\begin{equation}\label{eq:cov-bound}
\big|\E[T(x)\overline{T(y)}]\big|\le\E|T(e_1)|^2,\qquad x,y\in\S^d.
\end{equation}

\begin{theorem}[Spectral representation of isotropic fields on $\S^d$]\label{thm::spectral-representation}
Let $T$ be an isotropic random field on $\S^d$. Then
\begin{equation}\label{square-integrability}
\int_{\S^d}|T(x)|^2\,\di x<\infty\quad\P\text{-a.s.}
\end{equation}
and
\begin{equation}\label{series}
T(x)=\sum_{\ell=0}^\infty\sum_{m=1}^{n_{\ell;d}}a_{\ell m}Y_{\ell m}(x)\,,
\end{equation}
where the series converges both in $L^2(\W\times\S^d,\P\otimes\di x)$ and in $L^2(\P)$
for every fixed $x\in\S^d$. Moreover,
\begin{equation}\label{alm-def}
a_{\ell m}=\int_{\S^d}T(y)\overline{Y_{\ell m}(y)}\,\di y\,.
\end{equation}
\end{theorem}

\begin{proof}
Since $T$ is jointly measurable and $\E|T(x)|^2=\E|T(e_1)|^2$ for every
$x\in\S^d$, Tonelli's theorem gives
\[
\E\Big[\int_{\S^d}|T(x)|^2\,\di x\Big]=\omega_d\,\E|T(e_1)|^2<\infty,
\]
which implies~\eqref{square-integrability}. As in the proof of~\Cref{l2-dec}, we define
\[
T_{\mathrm{SO}(d+1)}\colon\mathrm{SO}(d+1)\to\C,\qquad g\mapsto T(ge_1),
\]
and, arguing as in~\eqref{argo-int-finito}, we obtain
\[
\E\Big[\int_{\mathrm{SO}(d+1)}|T_{\mathrm{SO}(d+1)}(g)|^2\,\di g\Big]<\infty.
\]
Hence $T_{\mathrm{SO}(d+1)}$ is a square-integrable $2$-weakly isotropic field on
$\mathrm{SO}(d+1)$, and it can be expanded by~\Cref{stoch-peter}. Moreover, by the proof
of~\Cref{l2-dec} applied to $T(\omega,\cdot)$, we have $T_{\mathrm{SO}(d+1)}^\Pi=0$
unless $\Pi$ has highest weight $(\ell,0,\dots,0)$. Denote by $T_L$ the partial sum
of~\eqref{series} up to $\ell=L$. Since all the other components vanish,
\Cref{stoch-peter} gives
\[
\lim_{L\to\infty}\E\int_{\mathrm{SO}(d+1)}\big|T(ge_1)-T_L(ge_1)\big|^2\,\di g=0
\qquad\text{and}\qquad
\lim_{L\to\infty}\E\big|T(ge_1)-T_L(ge_1)\big|^2=0.
\]
Since the image of the Haar measure under $g\mapsto ge_1$ is $\omega_d^{-1}\di x$, the
first limit gives the convergence of~\eqref{series} in $L^2(\W\times\S^d)$. On the other
hand, since every $x\in\S^d$ can be written as $x=ge_1$ for some $g\in\mathrm{SO}(d+1)$,
the second limit gives the convergence in $L^2(\P)$ for every fixed $x$.
\end{proof}

The spectral representation also describes the covariance of an isotropic field: it
splits into frequency blocks, one for each degree $\ell$, each weighted by a non-negative
number $C_\ell$. The sequence $(C_\ell\mid\ell\in\N)$, called the angular power spectrum
of the field, measures how much each frequency $\ell$ contributes to the covariance.

\begin{proposition}[Spectral representation of the covariance]\label{spectral-decomposition-variance}
Let $T$ be a zero-mean isotropic random field on $\S^d$. Then there exists a sequence
$(C_\ell\mid\ell\in\N)$ of non-negative numbers such that the coefficients $a_{\ell m}$
given in~\eqref{alm-def} satisfy
$\E[a_{\ell m}\overline{a_{\ell'm'}}]=C_\ell\,\delta_{\ell,\ell'}\,\delta_{m,m'}$, and
\begin{equation}\label{covariance-prop}
\E[T(x)\overline{T(y)}]=\sum_{\ell=0}^\infty C_\ell\,\frac{n_{\ell;d}}{\omega_d}\,
G_{\ell;d}(\langle x,y\rangle),\qquad x,y\in\S^d.
\end{equation}
\end{proposition}

\begin{proof}
For every $\ell\in\N$, let $(\psi_m^\ell\mid m\in[n_{\ell;d}])$ be an orthonormal basis of
$\mathbb Y_\ell^d$ with respect to the Bombieri inner product, and let
$Y_{\ell m}:=c_\ell\,\psi_m^\ell$ on $\S^d$, where $c_\ell>0$ is chosen so that
$\|Y_{\ell m}\|_{L^2(\S^d)}=1$ (cf.~\eqref{inva-bombieri}). If $(\Pi^\ell,\mathbb Y_\ell^d)$
is the irreducible representation of~\Cref{lemm-esplicita}, then, expanding
$\Pi^\ell(A)\psi_m^\ell$ in the basis $(\psi_{m'}^\ell\mid m'\in[n_{\ell;d}])$ and
multiplying by $c_\ell$, we get, for every $A\in\mathrm{SO}(d+1)$,
\begin{equation}\label{aaakzl}
Y_{\ell m}(A^{-1}x)=\big(\Pi^\ell(A)Y_{\ell m}\big)(x)=\sum_{m'=1}^{n_{\ell;d}}
\langle\Pi^\ell(A)\psi_m^\ell,\psi_{m'}^\ell\rangle_{\mathbb Y_\ell^d}\,Y_{\ell m'}(x),
\qquad x\in\S^d,
\end{equation}
and, in matrix form,
\begin{equation}\label{eq:Y-rotated}
\mathbf Y_\ell(A^{-1}x)=D^\ell(A)\,\mathbf Y_\ell(x),\qquad x\in\S^d,
\end{equation}
where $\mathbf Y_\ell(x)=(Y_{\ell1}(x),\dots,Y_{\ell n_{\ell;d}}(x))^\top$ and $D^\ell(A)$
is the matrix of the coefficients in~\eqref{aaakzl}, that is,
\[
\big(D^\ell(A)\big)_{mm'}:=\langle\Pi^\ell(A)\psi_m^\ell,\psi_{m'}^\ell\rangle_{\mathbb Y_\ell^d}.
\]
Since $\Pi^\ell(A)$ is unitary and $(\psi_m^\ell\mid m\in[n_{\ell;d}])$ is an orthonormal
basis, $D^\ell(A)$ is a unitary matrix, and the operator $\Pi^\ell(A)$ is represented in
this basis by $D^\ell(A)^\top$.

\smallskip\noindent
\textbf{The covariance of the coefficients is invariant.} Let
$\mathbf a_\ell:=(a_{\ell1},\dots,a_{\ell n_{\ell;d}})^\top$. By~\eqref{alm-def} and the
Cauchy--Schwarz inequality, each $a_{\ell m}$ has finite second moment, so that, for
$\ell,\ell'\in\N$, the matrix
$\Gamma^{\ell\ell'}:=\mathrm{Cov}(\mathbf a_\ell,\mathbf a_{\ell'})=\E[\mathbf a_\ell\,\mathbf a_{\ell'}^*]$, is well
defined. For every $A\in\mathrm{SO}(d+1)$,
\[
\begin{aligned}
\Gamma^{\ell\ell'}
&=\int_{\S^d}\int_{\S^d}\E[T(x)\overline{T(y)}]\,
\overline{\mathbf Y_\ell(x)}\,\mathbf Y_{\ell'}(y)^\top\,\di x\,\di y\\
&=\int_{\S^d}\int_{\S^d}\E[T(x)\overline{T(y)}]\,
\overline{\mathbf Y_\ell(A^{-1}x)}\,\mathbf Y_{\ell'}(A^{-1}y)^\top\,\di x\,\di y,
\end{aligned}
\]
where the first equality follows from~\eqref{alm-def} and Fubini's theorem, which applies
by~\eqref{eq:cov-bound} and the boundedness of the spherical harmonics, the second from
the isotropy of $T$ and the rotation invariance of the Lebesgue measure. Finally,
by~\eqref{eq:Y-rotated} the last integral equals
$\overline{D^\ell(A)}\,\Gamma^{\ell\ell'}\,D^{\ell'}(A)^\top$, and the unitarity of
$D^\ell(A)$ gives
\begin{equation}\label{SJP}
D^\ell(A)^\top\,\Gamma^{\ell\ell'}=\Gamma^{\ell\ell'}\,D^{\ell'}(A)^\top,
\qquad A\in\mathrm{SO}(d+1).
\end{equation}
Let $f\colon\mathbb Y_{\ell'}^d\to\mathbb Y_\ell^d$ be the linear map represented by
$\Gamma^{\ell\ell'}$ in the bases $(\psi_{m'}^{\ell'}\mid m'\in[n_{\ell';d}])$ and
$(\psi_m^\ell\mid m\in[n_{\ell;d}])$. Since $\Pi^\ell(A)$ and $\Pi^{\ell'}(A)$ are
represented by $D^\ell(A)^\top$ and $D^{\ell'}(A)^\top$, identity~\eqref{SJP} states
that $\Pi^\ell(A)\circ f=f\circ\Pi^{\ell'}(A)$ for every $A\in\mathrm{SO}(d+1)$.

\smallskip\noindent
\textbf{Schur's lemma.} If $\ell\neq\ell'$, then $(\Pi^\ell,\mathbb Y_\ell^d)$ and
$(\Pi^{\ell'},\mathbb Y_{\ell'}^d)$ have different highest weights (cf.~\Cref{lemm-esplicita}),
hence they are not equivalent, and \Cref{schur2} yields $f=0$, i.e.\
$\E[a_{\ell m}\overline{a_{\ell'm'}}]=0$ for all $m,m'$. If $\ell=\ell'$, \Cref{schur2} yields $f=C_\ell\,I_{\mathbb Y_\ell^d}$ for some
$C_\ell\in\C$, i.e.\ $\E[a_{\ell m}\overline{a_{\ell m'}}]=C_\ell\,\delta_{m,m'}$; in
particular $C_\ell=\E|a_{\ell1}|^2\ge0$.

\smallskip\noindent
\textbf{The covariance function.} Let $T_N$ be the partial sum of~\eqref{series} up to
$\ell=N$. By
\Cref{thm::spectral-representation}, $T_N(x)\to T(x)$ in $L^2(\P)$ for every
$x\in\S^d$, so that, by the previous step and the addition formula~\eqref{additional},
\begin{align*}
\E[T(x)\overline{T(y)}]&=\lim_{N\to\infty}\E[T_N(x)\overline{T_N(y)}]
=\lim_{N\to\infty}\sum_{\ell=0}^N C_\ell\sum_{m=1}^{n_{\ell;d}}Y_{\ell m}(x)
\overline{Y_{\ell m}(y)}\\
&=\sum_{\ell=0}^\infty C_\ell\,\frac{n_{\ell;d}}{\omega_d}\,G_{\ell;d}(\langle x,y\rangle),
\end{align*}
which is~\eqref{covariance}.
\end{proof}

\section*{Acknowledgements}
Most of this work was carried out while the author was a PhD student at the
University of Rome Tor Vergata. The author thanks Professor Domenico Marinucci for
suggesting the problem addressed in this note and for many helpful conversations, and
both him and Professor Giovanni Peccati for a careful reading of the manuscript and for
comments that considerably improved its presentation. The author acknowledges the support of the MUR Excellence Department
Project awarded to the Department of Mathematics, University of Rome Tor Vergata
(CUP E83C23000330006).

\bibliographystyle{abbrvurl}
 \bibliography{ref}

%\appendix
%\newpage

\end{document}